\documentclass[11pt]{amsart}
\usepackage[T1]{fontenc}
\usepackage{amsmath,amssymb,mathtools,microtype}
\usepackage[margin=1.12in]{geometry}
\usepackage[colorlinks=true,allcolors=blue]{hyperref}
\newtheorem{theorem}{Theorem}[section]
\newtheorem{lemma}[theorem]{Lemma}
\newtheorem{corollary}[theorem]{Corollary}
\newtheorem{proposition}[theorem]{Proposition}
\theoremstyle{definition}

\newcommand{\R}{\mathbb R}
\newcommand{\E}{\mathbb E}
\newcommand{\Z}{\mathbb Z}
\newcommand{\PP}{\mathbb P}
\newcommand{\one}{\mathbf 1}
\newcommand{\ip}[2]{\langle #1,#2\rangle}
\newcommand{\D}{\Delta}
\newcommand{\supp}{\operatorname{supp}}
\newcommand{\vol}{\operatorname{vol}}
\newcommand{\Span}{\operatorname{span}}

\newcommand{\cP}{\mathcal P}

\newcommand{\cL}{\mathcal L}
\newcommand{\cC}{\mathcal C}

\title[Common projections on tensor powers]{Sharp tensor asymptotics for common projections\\
and power $K$-functionals in weighted $\ell^p$}
\author{Asad Ullah}
\address{Department of Mathematics and Statistics, University of North Carolina at Charlotte, Charlotte, NC, USA}
\begin{document}
\begin{abstract}
Let $P_1,\ldots,P_m$ be strictly positive probability vectors on a finite
alphabet. We determine the least simultaneous norm of a projection onto
the constants in $\ell^p(P_j^{\otimes n})$, up to relative error $o(1)$.
After removal of the exponential term, the norm grows as $n^{r/(2p)}$
times a continuous positive function of an arithmetic phase. The integer
$r$ is the dimension of a face of a convex hull of centered log densities.
Tied densities outside this face contribute a Gaussian cone probability,
although their optimal simplex weights tend to zero. We obtain the
corresponding equivalent for the common overlap and identify the limiting
optimization problem for the power $K$-functional. In the affinely
independent nonlattice case the constants reduce to gamma products. For two endpoints the ratio of
intrinsic to ambient real interpolation norms has polynomial factor
$n^{1/(2p)-1/(2l)}$ at fine index $l$.
\end{abstract}
\maketitle

\section{Introduction}
Consider two probability vectors on the same alphabet. For one observation
the cheapest common projection onto constants amounts to choosing a
single average that is bounded for both norms. For $n$ observations one
may iterate this average, but the optimal average can use the entire
word. Even the order of the factor left after exponential normalization
depends on how many of the endpoint constraints remain effective.

computed the finite-block projection constant, identified
it with a power decomposition constant and obtained the exponential rate
for tensor powers. The concluding questions of include the
determination of the subexponential factor and the behavior of the
minimizing simplex parameter. These are the questions considered here.
The role of a common projection in comparing intrinsic and ambient
interpolation also arises for measurable subspaces with opposed exponent
profiles. For adapted sequences, decompositions respecting
the filtration provide another way to compare $K$-functionals
. Our endpoints have the same exponent throughout.

The common overlap has a separate interpretation. With equal prior
probabilities, the minimum probability of incorrectly excluding the true
distribution is the overlap divided by the number of hypotheses.
Indeed, on each word one excludes an index of least likelihood.
Mishra, Nussbaum and Wilde \cite{mnw} identified the exponential rate
of this probability with the multivariate Chernoff divergence.
We use exponential tilting and a local limit argument in the tradition
of Stone \cite{stone}. The local limit estimate is proved below since
one part of the tilted sum must stay bounded while another part varies
on the central limit scale.

For two distinct vectors $P,Q$, let $s$ be the minimizer of
$Z(t)=\sum_x P(x)^t Q(x)^{1-t}$ on $[0,1]$.
Write $C=-\log Z(s)$ and let $\sigma^2$ be the variance of
$\log(P/Q)$ under the normalized minimizing product.
If the values of this logarithm lie in no translate of a discrete
subgroup of $\R$, the least common projection norm satisfies
\begin{equation}\label{intro}
 \cP_n\sim e^{nC/p}(2\pi n\sigma^2)^{1/(2p)}
 \left[
 \frac{s^{(p-1)s}(1-s)^{(p-1)(1-s)}}
 {(p-1)B((p-1)s,(p-1)(1-s))}
 \right]^{1/p}.
\end{equation}
Here $B$ denotes Euler's beta function. For a binary alphabet
the nonlattice hypothesis always fails. Section~\ref{examples}
gives an example with two different subsequential constants.

\section{The finite interpolation problem}
Fix $1<p<\infty$, write $b=p-1$, $q=p/b$, and let
$\D_m=\{\lambda\in[0,1]^m:\sum_j\lambda_j=1\}$.
Let $w_j$ be positive probability vectors on a finite set $D$.
We use the norm $\|f\|_j^p=\sum_x w_j(x)|f(x)|^p$ and put
$X_j=\ell^p(w_j)$, $Y_j=\Span\{\one\}$ with the induced norm.
For $t_j>0$ set
\[
 K_p(t,f;X)=\inf_{\sum_j f_j=f}
       \left(\sum_j t_j^p\|f_j\|_j^p\right)^{1/p}.
\]
For two spaces, $t=(1,u)$, this lies between $2^{-1/q}K(u,f)$
and $K(u,f)$, by the two-dimensional norm inequalities.
Here $K$ is the usual sum functional of real interpolation
\cite{bl}. We keep the power convention when computing sharp constants.

\begin{proposition}[]\label{finite}
Let $\cP$ be the least value of $\max_j\|T:X_j\to X_j\|$
over common projections onto constants. Then
\begin{align}
 \cP&=\sup_{t_j>0}\frac{K_p(t,\one;Y)}{K_p(t,\one;X)}
       =\left(\min_{\lambda\in\D_m}F(\lambda)\right)^{-1/p},
       \label{dual}\\
 F(\lambda)&=\sum_{x\in D}
       \left(\sum_j\lambda_j w_j(x)^{-1/b}\right)^{-b}.
       \nonumber
\end{align}
If $\lambda$ minimizes $F$, the unique optimal average has coefficients
$a(x)=(\sum_j\lambda_j w_j(x)^{-1/b})^{-b}/F(\lambda)$.
\end{proposition}
\begin{proof}
Weighted H\"older gives
$\inf_{\sum c_j=1}\sum d_j|c_j|^p=(\sum d_j^{-1/b})^{-b}$
for $d_j>0$, with equality for $c_j$ proportional to $d_j^{-1/b}$.
Apply this first to $d_j=t_j^p$ and then at each $x$ to
$d_j=t_j^pw_j(x)$. The ratio to the power $p$ is $1/F(\lambda)$
with $\lambda_j=t_j^{-q}/\sum_i t_i^{-q}$.
These vectors fill the open simplex, whose closure is compact.
Projecting any ambient decomposition gives the lower bound for $\cP$.

Write $h(x)=\sum_j\lambda_jw_j(x)^{-1/b}$ at a minimizer.
The derivative towards the $j$th vertex is nonnegative, whence
$\sum_x h(x)^{-b-1}w_j(x)^{-1/b}\le F(\lambda)$.
The displayed coefficients sum to one. The $q$th power of their
dual norm at endpoint $j$ is at most $F(\lambda)^{1-q}$ since
$bq=b+1$. This proves the reverse bound. Every projection has the
form $Tf=(\sum_x a(x)f(x))\one$ with $\sum_x a(x)=1$.
The maximum of finitely many strictly convex functions
$\sum_x |a(x)|^q w_j(x)^{-1/b}$ is strictly convex, proving uniqueness.
\end{proof}

Take $D=\mathcal X^n$ and $w_j=P_j^{\otimes n}$.
We write $F_n,\cP_n$ for the quantities above and
$O_n=\sum_{x\in D}\min_j w_j(x)$. For each word the power mean
is at least the minimum and for uniform $\lambda$ it is at most
$m^b$ times the minimum. Thus
\begin{equation}\label{coarse}
 O_n\le\min F_n\le m^b O_n .
\end{equation}
The projection with coefficients $\min_jw_j/O_n$ has norm at most
$O_n^{-1/p}$ since $(\min_i w_i)^q w_j^{-1/b}\le\min_i w_i$.
We shall also compute its asymptotic efficiency.

\section{The face and the arithmetic phase}
Repeated probability vectors may be merged for the projection problem
by adding their simplex weights. We assume distinct vectors and $m\ge2$.
Define
\[
 \psi(s)=\log\sum_x\prod_j P_j(x)^{s_j},\quad
 C=-\min_{\D_m}\psi,\quad
 R(x)=e^C\prod_jP_j(x)^{s_j}
\]
where $s$ is any minimizer. Strict Cauchy--Schwarz for two distinct
vectors gives $C>0$. If two minimizers gave different $R$, strict
Cauchy--Schwarz at their midpoint would contradict minimality.
Hence $R$ is unique. Write
\[
 L_j=\log(P_j/R)+C,\qquad
 \mu_j=\E_R L_j,\qquad v_j=L_j-\mu_j.
\]
The derivative of $\psi$ towards vertex $j$ equals $\mu_j$, so
$\mu_j\ge0$. Also $\sum s_jL_j=0$ pointwise, hence
$s_j\mu_j=0$ for every $j$.

Equip the centered real functions on $\mathcal X$ with inner product
$\ip{f}{g}=\E_R(fg)$. Put $J=\{j:\mu_j=0\}$.
The polytope $B=\operatorname{conv}\{v_j:j\in J\}$ contains zero.
Let $B_0$ be its smallest face containing zero, and set
\[
 I=\{j\in J:v_j\in B_0\},\quad U=\Span B_0,\quad r=\dim U.
\]
\[
 V=\Span\{v_j:1\le j\le m\},\quad W=V\ominus U.
\]
A face contains all terms of any positive convex representation of
one of its points. Thus $\supp s\subset I$.
Zero belongs to the relative interior of $B_0$ since otherwise a
supporting hyperplane in its affine hull gives a smaller face.
In particular $B_0$ contains a ball about zero in $U$.
No $v_i$ with $i\in J$ is zero, since this would give
$P_i=e^{-C}R$, so $r\ge1$.

Write $v_j=u_j+z_j$ in $U\oplus W$. Define
\[
 \cC=\{y\in W:\ip{z_j}{y}>0\ \text{for all }j\in J\setminus I\},
 \qquad \gamma=\PP(G_W\in\cC)
\]
for a standard Gaussian $G_W$ on $W$. Empty constraints give $\gamma=1$.
Otherwise $0$ cannot belong to the convex hull of the indicated $z_j$.
Indeed a convex combination giving zero would lift to a point $u\in U$
of $B$. For small $\epsilon>0$, $-\epsilon u\in B_0$.
Writing zero as a strict convex combination of these two points
would force every contributing index into $I$. Separation now gives
$\gamma>0$, and each bounding hyperplane is Gaussian null.

Let $A(x)\in U$, $D(x)\in W$ represent evaluation on these spaces,
so $\ip{u}{A(x)}=u(x)$, $\ip{z}{D(x)}=z(x)$.
Under $R$ the pair is centered with identity covariance by the choice
of inner product. Fix $x_0$ and set $a=A(x_0)$,
\[
 H=\overline{\sum_{x\in\mathcal X}\Z(A(x)-a)}\subset U,\qquad
 \tau_n=na+H\in U/H .
\]
The differences span $U$ by nonsingularity of the covariance.
Write $H=E\oplus\Lambda$ with $E$ a vector space and $\Lambda$
a full lattice in $E^\perp\cap U$. To see this, take a maximal vector
subspace $E$ in $H$. If the orthogonal remainder were nondiscrete,
integer multiples of a sequence tending to zero with convergent unit
directions would give a new line in $H$. A discrete spanning subgroup
is a lattice, as reduction modulo any independent spanning set of
its elements leaves finitely many representatives in a bounded cell.
Thus $U/H$ is compact. On $\tau=t+H$ use the measure
\[
 M_\tau(f)=\vol(\Lambda)\sum_{\ell\in\Lambda}
             \int_E f(t+\ell+e)\,de ,
\]
where volume means covolume and zero-dimensional factors have mass one.
In particular $M_\tau$ is ordinary Lebesgue measure when $H=U$.

For $\alpha\in\D_I$ put
\[
 k_\alpha(x)=\left(\sum_{i\in I}\alpha_i
             e^{-\ip{v_i}{x}/b}\right)^{-b},\qquad
 h(x)=\exp\left(\min_{i\in I}\ip{v_i}{x}\right).
\]
Set $d(\tau)=M_\tau(h)$ and
$f(\tau)=\min_{\alpha\in\D_I} M_\tau(k_\alpha)$, allowing infinite
integrals. We prove existence and uniqueness below.

\begin{theorem}\label{main}
With the preceding conventions,
\begin{align}
 O_n&=e^{-nC}(2\pi n)^{-r/2}\{\gamma d(\tau_n)+o(1)\},\label{over}\\
 \cP_n&=e^{nC/p}(2\pi n)^{r/(2p)}
                  \{\gamma f(\tau_n)\}^{-1/p}(1+o(1)).\label{proj}
\end{align}
Both functions are continuous and strictly positive. The minimizer
$\alpha(\tau)$ defining $f$ is unique and continuous. Extend it by
zeros outside $I$. Every choice $\lambda^{(n)}$ minimizing $F_n$
satisfies $\|\lambda^{(n)}-\alpha(\tau_n)\|_1\to0$.
\end{theorem}

In particular a tied index can affect the leading constant without
receiving a positive limiting weight. The distinction between $I$ and
$J$ accounts for this phenomenon.

\section{A local limit estimate with a Gaussian component}
Let $(S_n,T_n)$ be the sum of $n$ independent copies of $(A,D)$
under $R$. Use orthonormal coordinates throughout.
\begin{lemma}\label{llt}
Along any subsequence with $\tau_n\to\tau$, the measures
\[
 \nu_n=(2\pi n)^{r/2}\cL(S_n,T_n/\sqrt n)
\]
converge vaguely to $M_\tau\otimes\cL(G_W)$, where $\cL$ denotes law.
The same convergence holds against a.e.\ continuous functions
(with respect to the limit) bounded by $K e^{-c|x|}$ in the first
variable, uniformly in the second, for $K,c>0$.
\end{lemma}
\begin{proof}
Use $\widehat g(t)=\int e^{-i\ip{t}{x}}g(x)\,dx$.
Let $\phi(t,w)=\E_R\exp(i\ip{t}{A}+i\ip{w}{D})$.
For $g$ with smooth compactly supported Fourier transform,
Fourier inversion gives
\begin{equation}\label{fourier}
 \int g(x)e^{i\ip{w}{y}}\,d\nu_n
 =\frac{(2\pi n)^{r/2}}{(2\pi)^r}
 \int\widehat g(t)\phi(t,w/\sqrt n)^n\,dt .
\end{equation}
Equality in the triangle inequality gives
$|\phi(t,0)|=1$ precisely on
$H^*=\{t:\ip{t}{H}\subset 2\pi\Z\}$, where the notation means
$\ip{t}{h}\in2\pi\Z$ for every $h\in H$.
This set is discrete. At $l\in H^*$,
$\phi(l+t,w)=e^{i\ip{l}{a}}\phi(t,w)$.
Near zero the Taylor expansion is
$1-(|t|^2+|w|^2)/2+O((|t|+|w|)^3)$ by finite support.
Consequently the modulus is at most
$\exp(-c(|t|^2+|w|^2))$ in a small ball.
Outside disjoint small neighborhoods of the finitely many relevant
$l$, compactness bounds the modulus by $\rho<1$ for large $n$
and fixed $w$. In each neighborhood substitute $t=l+u/\sqrt n$.
Dominated convergence against $e^{-c|u|^2}$ gives the limit
\[
 e^{-|w|^2/2}\sum_{l\in H^*}\widehat g(l)e^{i\ip{l}{t_0}}
 =e^{-|w|^2/2} M_\tau(g),\qquad \tau=t_0+H.
\]
Here the Gaussian integral cancels $(2\pi)^{-r/2}$.
The last equality follows by periodizing $\int_E g(e+\cdot)\,de$
on the lattice complement. Its Fourier coefficients are
$\widehat g(l)/\vol(\Lambda)$ by integration over a fundamental cell,
and its Fourier series converges absolutely by rapid decay.

We give the approximation details since the original distribution
may have finite support even when $H=U$. Choose a nonnegative Schwartz
function $g_0$ with smooth compactly supported Fourier transform,
at least one on the unit cube centered at zero. One can square the
modulus of the inverse transform of a smooth bump of positive integral,
then dilate and multiply by a constant. In \eqref{fourier} take $w=0$
and translate $g_0$ arbitrarily. The absolute bound on the integral
is independent of translation by the same Gaussian estimate.
Thus for unit cubes $Q$,
\begin{equation}\label{cube}
 \sup_{n,Q}\nu_n(Q\times W)<\infty .
\end{equation}
The analogous bound for $M_\tau$ follows from lattice discreteness.
For $g\in C_c^\infty(U)$, cutting off $\widehat g$ by
$\chi(t/L)$, $\chi\in C_c^\infty$ equal to one near zero,
gives convergence in Schwartz seminorms as $L\to\infty$ by rapid
decay of all derivatives. Summing cube suprema using \eqref{cube}
extends the Fourier limit to such $g$, then uniform approximation on
a fixed compact extends it to $C_c(U)$.

For $g\ge0$ in $C_c(U)$ the induced finite measures on $W$ therefore
converge weakly by the continuity theorem for characteristic functions
(applied after normalization when the limiting mass is positive).
If the limiting mass vanishes, convergence follows from total mass.
Finite sums of products approximate compactly supported continuous
functions uniformly on compact rectangles, with cutoffs on a larger
rectangle. This proves vague convergence. For the final assertion,
sum \eqref{cube} outside a large ball in $U$ against the exponential
bound. On the remaining ball, a continuous compact majorant in $U$
gives tightness in $W$ by the preceding weak convergence. The bounded
a.e.\ continuous test function criterion on compact sets now applies,
using truncation radii with null boundary.
\end{proof}

\section{Optimization on the limiting face}
\begin{lemma}\label{face}
The integral $M_\tau(k_\alpha)$ is finite exactly when zero is
interior in $U$ to the convex hull of $\{v_i:\alpha_i>0\}$.
The assertions about $f,d,\alpha$ in Theorem~\ref{main} hold.
\end{lemma}
\begin{proof}
If the hull contains a ball of radius $c>0$, some supported vector
satisfies $\ip{v_i}{x}\le-c|x|$ at each $x$.
Thus $k_\alpha(x)\le(\min_{\alpha_i>0}\alpha_i)^{-b}e^{-c|x|}$.
This bound persists, with a fixed larger constant, on a neighborhood
of $\alpha$ since the original positive coordinates stay bounded below.
The same argument gives exponential decay of $h$.
Otherwise separation gives a unit vector $u$ with
$\ip{v_i}{u}\ge0$ on the support. On every ball of fixed radius
centered at $tu$, $t\ge0$, the kernel is bounded below by a common
positive constant. Choose the radius larger than the covering radius
of $\Lambda$ plus one. Each ball has $M_\tau$-mass bounded below
by a positive constant, since it contains a unit ball in one
translated $E$-slice. A disjoint sequence proves divergence.

Locally in the torus choose convergent representatives for convergent
phases, by reducing small differences modulo the lattice.
Fatou's lemma on the fixed group $H$ gives joint lower semicontinuity.
The exponential estimate and the cube bound give joint continuity at
every finite point. A uniform vector has finite value, so compactness
gives a finite minimizer. Two different minimizers would, by strict
convexity of $t^{-b}$, give identical sums of exponentials on the
coset, first almost everywhere and then everywhere by continuity.
There exists $u\in H$ with all $\ip{v_i}{u}$ distinct. Indeed take a
basis $h_1,\ldots,h_r$ from $H$ and try
$u=\sum_{k=1}^r N^{k-1}h_k$ for positive integers $N$.
Each pair excludes finitely many roots of a nonzero polynomial
since distinct $P_i$ give distinct $v_i$ on $I$.
Evaluation at $t_0+ku$, $0\le k<|I|$, gives an invertible Vandermonde
system for the coefficient differences multiplied by
$e^{-\ip{v_i}{t_0}/b}$. Thus the minimizer is unique.
For convergent phases, test with the limiting phase's minimizer
for the upper bound and use lower semicontinuity at any cluster point
of minimizers for the lower bound. This proves both continuities.
Finally $0<d\le f\le |I|^b d$ by the pointwise comparison in
\eqref{coarse}, and $d$ is continuous by exponential decay.
\end{proof}

\begin{proof}[Proof of Theorem~\ref{main}]
For $x\in U$, $y\in W$ define
\[
 B_{jn}(x,y)=n\mu_j+\ip{u_j}{x}+\sqrt n\ip{z_j}{y},\quad
 h_n=\exp(\min_j B_{jn}),\qquad
 k_{n,\lambda}=\left(\sum_j\lambda_j e^{-B_{jn}/b}\right)^{-b}.
\]
On a word, $w_j=R^{\otimes n}\exp(-nC+B_{jn}(S_n,T_n/\sqrt n))$.
Consequently
\begin{equation}\label{tilt}
 (2\pi n)^{r/2} e^{nC}(O_n,F_n(\lambda))
 =\left(\int h_n\,d\nu_n,\int k_{n,\lambda}\,d\nu_n\right).
\end{equation}
Fix a subsequence with convergent phase $\tau_n\to\tau$.
For fixed strictly positive $\lambda$,
$h_n\le h$ and $k_{n,\lambda}\le(\min_j\lambda_j)^{-b}h$.
Off the bounding hyperplanes of $\cC$ the limits are
\[
 \one_{\cC}(y)h(x),\qquad
 \one_{\cC}(y)\left(\sum_{i\in I}\lambda_i
                        e^{-\ip{v_i}{x}/b}\right)^{-b}.
\]
Indeed inside the cone all terms $B_{jn}$ outside $I$ tend to
$+\infty$, while outside its closure at least one tends to $-\infty$.
Convergence is uniform on compact sets separated from the hyperplanes.
After the tail truncations in Lemma~\ref{llt}, the mass of closed
strips about these hyperplanes has arbitrarily small limsup by vague
convergence and Gaussian nullity. Hence the integrals converge to the
integrals of these limits. This proves \eqref{over} along the subsequence.

For an upper bound on the scaled minimum use
$\lambda=(1-\epsilon)\alpha(\tau)+\epsilon(1/m,\ldots,1/m)$.
The limiting integral is at most
$\gamma(1-\epsilon)^{-b} f(\tau)$.
Let $\epsilon\downarrow0$. For the converse take minimizing vectors
converging, after further extraction, to $\lambda^*$.
On compact subsets of $U\times\cC$ the denominator sum converges
uniformly to $\sum_{i\in I}\lambda_i^*e^{-\ip{v_i}{x}/b}$.
Truncate its negative power at height $L$, defining the truncated
value at zero to be $L$. This is a continuous operation.
Test against compact continuous cutoffs between zero and one
in $U\times\cC$, then exhaust that open set and let $L\uparrow\infty$.
By monotone convergence the lower limit is at least
\[
 \gamma\,a_*^{-b}M_\tau(k_{\lambda_I^*/a_*}),
 \qquad a_*=\sum_{i\in I}\lambda_i^* ,
\]
interpreted as infinity if $a_*=0$.
The upper bound forces $a_*=1$ and $\lambda^*=\alpha(\tau)$
by positivity and uniqueness. Compactness of the phase torus and
Lemma~\ref{face} turn these subsequence statements into the asserted
full-sequence limits. Taking the negative $1/p$ power is legitimate
since $f$ has positive minimum on the torus.
\end{proof}

\section{Consequences for the averaging functionals}
Let $a_n$ denote the optimal coefficients and
$c_n=\min_j w_j/O_n$ the coefficients based on minima.
For a coefficient vector $c$ write $T_c f=(\sum c(x)f(x))\one$ and
$\|T_c\|_{\max}=\max_j\|T_c:X_j\to X_j\|$.
\begin{corollary}\label{eff}
Along $\tau_n\to\tau$, the laws of $(S_n,T_n/\sqrt n)$ under the
probability vectors $a_n$ and $c_n$ converge respectively to
\[
 \frac{k_{\alpha(\tau)}\,dM_\tau}{f(\tau)}
       \otimes\cL(G_W\mid G_W\in\cC),\qquad
 \frac{h\,dM_\tau}{d(\tau)}
       \otimes\cL(G_W\mid G_W\in\cC).
\]
Moreover, with $D_i(\tau)=M_\tau(h^q e^{-\ip{v_i}{\cdot}/b})$,
\begin{equation}\label{ratio}
 \frac{\|T_{c_n}\|_{\max}}{\cP_n}
 =\frac{ f(\tau_n)^{1/p}}{d(\tau_n)}
         \left(\max_{i\in I} D_i(\tau_n)\right)^{1/q}+o(1).
\end{equation}
\end{corollary}
\begin{proof}
For $a_n$, insert a bounded nonnegative continuous test function in
the lower bound argument following \eqref{tilt}, and divide by the
convergent scaled minimum. Applying the same lower bound to a constant
minus the function proves the upper bound. The proof for $c_n$ uses
the overlap limit directly. For the norm, the $q$th power at endpoint
$j$ equals
\[
 O_n^{-q} e^{-nC}(2\pi n)^{-r/2}
           \int h_n^q e^{-B_{jn}/b}\,d\nu_n .
\]
The integrand is at most $h_n$ since $q-1/b=1$.
On the cone it tends to zero for $j\notin I$ and to
$h^q e^{-\ip{v_j}{x}/b}$ otherwise. Outside the closed cone it
tends to zero. The same truncation proof gives limits zero and
$\gamma D_j(\tau)$ respectively. The $D_i$ are continuous by
domination by $h$. Substitution in \eqref{over} and \eqref{proj}
cancels the Gaussian and exponential factors and yields \eqref{ratio}.
\end{proof}

\section{Two endpoints and the real interpolation norm}\label{real}
The supremum in \eqref{dual} allows the scale to depend on $n$.
We now integrate over all scales at a fixed $0<\theta<1$.
For $0<l\le\infty$ write
\[
 \|f\|_{\theta,l;p}=
 \|u^{-\theta}K_p((1,u),f;X)\|_{L^l(du/u)}.
\]
Use the same convention for $Y$. Let $P,Q$ be distinct and positive,
$L=\log(P/Q)$, and set
\[
 Z=\sum P^{1-\theta}Q^\theta,\quad
 R_\theta=P^{1-\theta}Q^\theta/Z,\quad
 m_\theta=\E_{R_\theta} L,\quad
 \sigma^2=\operatorname{Var}_{R_\theta}L>0 .
\]
Put $g(t)=e^{-\theta t}(1+e^{-t/b})^{-b}$,
$\varphi_\sigma(t)=e^{-t^2/(2\sigma^2)}/(\sqrt{2\pi}\sigma)$.
If the differences of values of $L$ generate a dense subgroup,
let $G$ be the constant $\int_\R g$ and $A_a=\int_\R g$.
Otherwise let $h_0>0$ be the maximal span, so the differences
generate $h_0\Z$, and put
\[
 G(t)=h_0\sum_{k\in\Z}g(t-kh_0),\qquad
 A_a=\left(h_0^{-1}\int_0^{h_0}G(t)^a\,dt\right)^{1/a}
\]
with $A_\infty=\max G$ in the lattice case.
All unqualified function norms below use Lebesgue measure on $\R$.
\begin{theorem}\label{realtheorem}
For $a=l/p$ with $1/\infty=0$,
\[
 \frac{\|\one\|_{\theta,l;p;Y}}{\|\one\|_{\theta,l;p;X}}
 \sim Z^{-n/p} n^{1/(2p)-1/(2l)}
 \left(\frac{\|g\|_a}{A_a\|\varphi_\sigma\|_a}\right)^{1/p}.
\]
For $l=p$ the quotient equals $Z^{-n/p}$ exactly. For the ordinary
sum $K$-functional the stated exponential and polynomial orders hold
with two-sided constants.
\end{theorem}
\begin{proof}
Let $U_n$ be the sum of $n$ copies of $L$ under $R_\theta$ and
$B_n(t)=\E g(t-U_n)$. Set $t=p\log u$.
The scalar minimization of Proposition~\ref{finite} gives
\[
 u^{-p\theta}K_p((1,u),\one;X)^p
 =e^{-\theta t}\sum_{\mathcal X^n}P^{\otimes n}
                 (1+e^{(U_n-t)/b})^{-b}
 =Z^n B_n(t).
\]
For $Y$ the corresponding expression is $g(t)$. Since $du/u=dt/p$,
the quotient to the power $p$ is $\|g\|_a/(Z^n\|B_n\|_a)$.
Tonelli proves the exact assertion for $a=1$.

Choose $c$ among the values of $L$. We claim, uniformly in $t$,
\begin{equation}\label{moving}
 \sqrt n B_n(t)=
 \varphi_\sigma((t-nm_\theta)/\sqrt n)\,G(t-nc)+o(1).
\end{equation}
Here are details for the moving center. The one-dimensional
cube estimate \eqref{cube}, applied to $(L-m_\theta)/\sigma$,
bounds $\sqrt n$ times the probability of each interval of length
one uniformly, also after translations. The function $g$ and all
its derivatives decay exponentially at both ends, by differentiation
of its formula (on the negative half-line use
$e^{(1-\theta)t}(1+e^{t/b})^{-b}$).
First cut off its Fourier transform as in Lemma~\ref{llt}.
The resulting error in $\sqrt n B_n$ is uniformly bounded by a
constant times the sum of unit-interval suprema of the approximation
error, tending to zero. This also controls the error in $G$.

For the cutoff function use inversion with integrand
$\widehat g(v)e^{ivt}(\E e^{-ivL})^n$ and factor $1/(2\pi)$.
The frequencies of modulus one are zero alone or $2\pi\Z/h_0$.
Around each relevant frequency $v_0$ put $v=v_0+w/\sqrt n$.
After removing $e^{iv_0(t-nc)}e^{iw(t-nm_\theta)/\sqrt n}$,
the remaining integrand converges in $L^1(dw)$ to
$\widehat g(v_0)e^{-\sigma^2w^2/2}$ by the Gaussian bound in
Lemma~\ref{llt}. The removed factors have modulus one, so the
error is uniform in $t$. Fourier inversion of the Gaussian and
the periodization formula give \eqref{moving}.

To justify integration even for $a<1$, write
$B_n(t)=\E g(t-U'_k-U''_{n-k})$ for independent halves,
$k=\lfloor n/2\rfloor$. If $d=|t-nm_\theta|$, either one centered
half exceeds $d/3$ in absolute value or $|t-U_n|\ge d/3$.
On either exceptional half event condition on that half and use
the unit-interval bound and summability of the suprema of $g$
for the other half. Each event has probability at most
$2e^{-c_1 d^2/n}$ by the bounded-sum exponential inequality:
for a centered summand of range length $D$, the log moment generating
function has second derivative at most $D^2/4$ (a tilted variance,
bounded by the mean squared distance from the range midpoint).
Integration twice and optimization of the exponential Markov bound
give the claim. On the remaining event, sum the interval bound for
$U_n$ against the tail of $g$. Thus for $n\ge2$,
\[
 \sqrt n B_n(t)\le C_1(e^{-c_1d^2/n}+e^{-c_2d}).
\]
At $t=nm_\theta+\sqrt n x$ this gives an integrable majorant
after raising to any fixed positive power.

For finite $a$, \eqref{moving} and this majorant reduce the scaled
integral to that of
$\varphi_\sigma(x)^aG(n(m_\theta-c)+\sqrt n x)^a$.
In the periodic case this tends after integration to
$A_a^a\int\varphi_\sigma^a$. Indeed approximate the continuous
periodic factor by trigonometric polynomials uniformly and use
the Riemann--Lebesgue lemma on every nonconstant term.
For the supremum choose a maximizing phase within $h_0$ of
$nm_\theta$ in the $t$ variable, or simply take $t=nm_\theta$
in the nonlattice case. Hence
$\|B_n\|_a\sim n^{1/(2a)-1/2}A_a\|\varphi_\sigma\|_a$.
The norm comparison in Section 2 finishes the proof.
\end{proof}

The result measures a genuine subspace loss. Take the disjoint union
of all word blocks, with endpoint weights $P^{\otimes n}$ and
$Q^{\otimes n}$ on block $n$. Multiplication by a block indicator
is contractive at both endpoints and on the block-constant subspaces.
Restricting decompositions and extending by zero therefore preserve
both functionals on a single block. Since $Z<1$, the inverse
comparison is unbounded at every interior parameter. More explicitly,
choose blocks with quotient at least $2^{2k}$ and normalize each
indicator to ambient interpolation norm one. Their sum with
coefficients $2^{-k}$ belongs to the ambient space by the triangle
inequality for $K$ and the $\min(1,l)$-power triangle inequality
for the outer norm (use the ordinary $K$ convention here).
Indeed the interpolation norm controls $K(1,\cdot)$ by restriction
to $[1,2]$, so the series converges in the sum space, and Fatou's
lemma passes the bound to the limit. Intrinsic membership would
force its norm to dominate $2^k$ for each $k$ by restriction,
a contradiction.

\section{Explicit constants and examples}\label{examples}
\subsection{Independent contrasts}
Suppose $I=\{1,\ldots,r+1\}$, the $v_i$ are affinely independent,
and $H=U$. Then $s_i>0$ on $I$ by relative interior and uniqueness
of barycentric coordinates. Let $\Sigma$ be the covariance under
$R$ of $(\log(P_i/P_{r+1}))_{i\le r}$.
The coordinates $t_i=\ip{v_i-v_{r+1}}{x}$ have Jacobian
$\sqrt{\det\Sigma}$ since their row Gram matrix is $\Sigma$.
Putting $t_{r+1}=0$ gives
$\ip{v_i}{x}=t_i-\sum_{j\le r}s_jt_j$.
Consequently
\begin{align}
 f&=\frac{b^r}{\sqrt{\det\Sigma}}
 \frac{\prod_{i\in I}\Gamma(bs_i)}{\Gamma(b)}
 \prod_{i\in I}s_i^{-bs_i},\qquad
 d=\frac{1}{\sqrt{\det\Sigma}\prod_{i\in I}s_i}.\label{explicit}
\end{align}
Indeed at positive $\alpha$ put
$y_i=(\alpha_i/\alpha_{r+1})e^{-t_i/b}$, $i\le r$.
The kernel integral becomes
\[
 \frac{b^r\prod_i\alpha_i^{-bs_i}}{\sqrt{\det\Sigma}}
 \int_{(0,\infty)^r}\frac{\prod_{i\le r}y_i^{bs_i-1}}
 {(1+\sum_{i\le r}y_i)^b}\,dy.
\]
Represent the denominator's reciprocal by
$\Gamma(b)^{-1}\int_0^\infty u^{b-1}e^{-u(1+\sum y_i)}\,du$.
Integrate each $y_i$ first to obtain $\Gamma(bs_i)u^{-bs_i}$,
then integrate $u$ to obtain $\Gamma(bs_{r+1})$.
Weighted AM--GM applied to $\alpha_i/s_i$ shows the unique minimum
occurs at $\alpha=s$. Boundary values are infinite by Lemma~\ref{face}.
For $d$, partition according to the minimizing index $j$ and use
$t'_i=t_i-t_j$ for $i\ne j$, including $t_{r+1}=0$ as needed.
This change has absolute determinant one by integer invertibility.
On the positive orthant the integrand is $e^{-\sum_{i\ne j}s_i t'_i}$.
Summing $\prod_{i\ne j}s_i^{-1}$ over $j$ proves \eqref{explicit}.
For two endpoints $\gamma=1$, yielding \eqref{intro}.

\subsection{Alternating constants}
Take $P=(u,1-u)$ and $Q=(1-u,u)$, $1/2<u<1$.
Then $s=(1/2,1/2)$ by symmetry and strict convexity along the
contrast, $R$ is uniform and $C=-\log(2\sqrt{u(1-u)})$.
With $a_0=\log(u/(1-u))$, the evaluation step in a unit coordinate
is $\pm1$ and $v_1=-v_2=a_0/2$ in that coordinate.
Both phase cosets are reflection invariant, so uniqueness forces
$\alpha=(1/2,1/2)$. Hence
\[
 f(\tau_n)=2\sum_{k\equiv n\pmod 2}
       \cosh(a_0 k/(2b))^{-b}.
\]
The even value is strictly larger. In fact the Fourier transform
of $F(x)=\cosh(cx)^{-b}$, $c=a_0/(2b)$, is
\[
 \widehat F(t)=\frac{2^{b-1}}{c\Gamma(b)}
       |\Gamma(b/2+it/(2c))|^2>0 ,
\]
by $y=e^{2cx}$ and Euler's beta integral. Periodization with period
two gives the difference as $2\sum_{j\ {\rm odd}}\widehat F(\pi j)>0$.
Thus replacing the phase function by a single constant would fail.

\subsection{A tied constraint}
On four equally likely points under $R$, let $X,Y$ be independent
symmetric signs. Fix $a_1>0$, $C=\log\cosh a_1$, and take densities
relative to $R$ given by
$e^{a_1X-C},e^{-a_1X-C},e^{a_1Y-C}$.
The vector $(1/2,1/2,0)$ gives the minimum: every simplex product
has sum $e^{-C}\E_R e^{a_1((s_1-s_2)X+s_3Y)}\ge e^{-C}$ by Jensen.
All indices tie, but $B_0$ is the segment joining $\pm a_1 X$.
The extra condition is a single positive Gaussian coordinate,
so $\gamma=1/2$. Adding the third endpoint multiplies the optimal
norm by $2^{1/p}(1+o(1))$ while its minimizing weight tends to zero.

\subsection{A three-outcome contrast}
The below, equal and above categories used for discrete quantile
forecasts in \cite{audit} give a finite alphabet on which the
nonlattice case already occurs. For example take
$Q=(1,1,1)/3$ and $P=(1,2,3)/6$ in that order.
The differences generate the group spanned over $\Z$ by $\log 2$
and $\log 3$. Their ratio is irrational by unique factorization,
so the group is dense. Formula \eqref{intro} applies to independent
repetitions. This example concerns the norm of an average on words
and makes no assertion about sequential testing validity.

\section{Further questions}
Theorem~\ref{realtheorem} gives only equivalent bounds for the usual
sum functional. Its precise leading constant would require controlling
the change of scale in passing from a power infimum to a sum infimum.
A second question concerns the speed at which weights outside $I$
vanish. In the four-point example, a quantitative analysis would have
to resolve the transition near the boundary of the Gaussian half-space.
The weak convergence used here gives no rate for that transition.

\section*{Use of generative artificial intelligence}
OpenAI's ChatGPT assisted with the literature search and preparation of the \LaTeX{} source.

\end{document}